\documentclass[11pt]{article}
\usepackage{cite}
\usepackage{mathrsfs}
\usepackage{amsfonts}
\usepackage{amsmath}
\usepackage{amsfonts,amssymb,color}
\IfFileExists{dsfont.sty}{\usepackage{dsfont}}{}
\usepackage{curves}
\usepackage{mathrsfs}
\usepackage{pifont}
\usepackage{amssymb}
\usepackage{latexsym,amsmath,amssymb,amsfonts,epsfig,graphicx,cite,psfrag}
\usepackage{eepic,color,colordvi,amscd}
\usepackage[colorlinks=true,citecolor=blue,linkcolor=blue,urlcolor=black,
    hyperfootnotes=false,bookmarksnumbered=true]{hyperref}
\usepackage[figure]{hypcap}
\renewcommand*{\eqref}[1]{\hyperref[#1]{\textup{(\ref*{#1})}}}
\newcommand{\partref}[1]{\hyperref[#1]{\textup{(\ref*{#1})}}}
\hypersetup{pdfauthor={Di Wu, Chundi Yang},pdftitle={Near-optimal colorability of (P2 union P4, Kt-e)-free graphs}}

\newtheorem{theorem}{Theorem}[section]

\newtheorem{lemma}{Lemma}[section]
\newtheorem{corollary}{Corollary}[section]

\newtheorem{problem}{Problem}[section]

\newtheorem{observation}{Observation}[section]

\newcommand{\qed}{\hfill\rule{0.5em}{0.809em}}

\def\emptyset{\mbox{{\rm \O}}}

\def\qed{\unskip\nobreak\hfill\penalty50\hskip1em\hbox{}\nobreak\hfill\rule{4pt}{7pt}{\parfillskip=0pt\par}}

\def\pf{\noindent {\it Proof. }}

\ifdefined\pdfgentounicode
  \input glyphtounicode
\fi
\begin{document}

\title{Near-optimal colorability of $(P_2\cup P_4,K_t-e)$-free graphs}

\author{{Di Wu$^{1}$\thanks{Corresponding author: diwu@njit.edu.cn. Supported by NSFC (12601670) and the Scientific Research Foundation of Nanjing Institute of Technology (YKJ202448).},\quad Chundi Yang$^{1}$\thanks{Email: 1227807965@qq.com}}\\
       {\small $^{1}$Department of Mathematics and Physics, Nanjing Institute of Technology}\\
       {\small 1 Hongjing Avenue, Nanjing, 211167, China}}
\date{}
\begingroup
\renewcommand{\textdagger}{\ensuremath{\dagger}}
\maketitle
\endgroup

\begin{abstract}
Let $P_2\cup P_4$ be the disjoint union of a path on 2 vertices and a path on 4 vertices, and let $K_t-e$ be the graph obtained from the complete graph on $t$ vertices by deleting an edge. In this paper, we prove that if $G$ is a $(P_2\cup P_4,K_t-e)$-free graph, where $t\ge4$, then $\chi(G)\le\max\{\binom{2t-3}{3},\omega(G)\}$. Thus the class of $(P_2\cup P_4,K_t-e)$-free graphs is near-optimally colorable for each $t\ge4$, answering a question of Ju and Huang for $P_2\cup P_4$. For $t=5$, we improve the bound to $\chi(G)\le\max\{17,\omega(G)\}$. We also prove that if $\omega(G)\ge\max\{4t-10,(t-2)^2\}$, then $\chi(G)=\omega(G)$ and we can find a maximum clique and an optimal coloring of $G$ in $O(|V(G)|^3)$ time. For each $t\ge5$, we construct a $(P_2\cup P_4,K_t-e)$-free graph $G$ with $\chi(G)=\omega(G)+1=\left\lfloor\frac{(t-1)^2}{4}\right\rfloor$.

\begin{flushleft} {\em Key words and phrases:} clique number; binding function; near-optimal colorability

\end{flushleft}
\end{abstract}

\section{Introduction}

\begin{figure}[!ht]
	\centering
	\includegraphics[width=9cm]{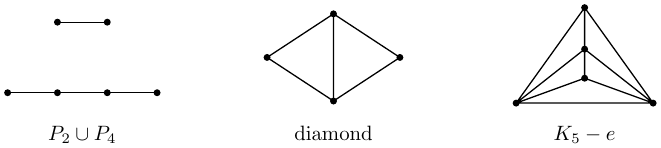}
	\caption{The graphs $P_2\cup P_4$, diamond and $K_5-e$.}\label{fig:small}
\end{figure}

All graphs considered in this paper are finite and simple. We use $P_k$, $C_k$ and $K_k$ to denote a path, a cycle and a complete graph on $k$ vertices, respectively. For two vertex-disjoint graphs $H$ and $F$, let $H\cup F$ denote their disjoint union. The {\em join} $H+F$ is obtained from $H\cup F$ by joining every vertex of $H$ to every vertex of $F$. Let $K_t-e$ be the graph obtained from $K_t$ by deleting an edge. A {\em diamond} is the graph $K_4-e$. See Figure~\ref{fig:small} for $P_2\cup P_4$, the diamond and $K_5-e$.

For $X\subseteq V(G)$, let $G[X]$ be the subgraph {\em induced} by $X$. Let $G-X=G[V(G)\setminus X]$ and $G-v=G-\{v\}$. Let $\overline G$ denote the {\em complement} of $G$. A graph $G$ is {\em $H$-free} if no induced subgraph of $G$ is isomorphic to $H$. We say that $G$ is $(H_1,H_2)$-free if $G$ is both $H_1$-free and $H_2$-free. A graph with no cycle is a {\em forest}. A forest is {\em linear} if each of its components is a path.

For distinct vertices $u,v$ of $G$, we write $u\sim v$ if $uv\in E(G)$ and $u\not\sim v$ otherwise. Let $N_G(v)$ be the set of neighbors of $v$ in $G$. We omit the subscript $G$ when there is no confusion. For $X\subseteq V(G)$, let $N_X(v)=N_G(v)\cap X$.

For disjoint sets $X,Y\subseteq V(G)$, we say that $X$ is {\em complete} to $Y$ if every vertex of $X$ is adjacent to every vertex of $Y$, and {\em anticomplete} to $Y$ if there is no edge between them. We use the same terminology when one of the sets consists of a single vertex. A vertex is {\em universal} if it is adjacent to every other vertex of the graph.

A set of pairwise adjacent vertices is a {\em clique}, and a set of pairwise nonadjacent vertices is a {\em stable set}. The {\em clique number} $\omega(G)$ is the maximum size of a clique in $G$. A graph is {\em complete $k$-partite} if its vertex set can be partitioned into $k$ stable sets, called {\em parts}, any two of which are complete to each other. When $k=2$, such a graph is called a {\em complete bipartite graph}. We use $K_{m,n}$ to denote the complete bipartite graph with parts of sizes $m$ and $n$.

A {\em coloring} of $G$ is a mapping $\varphi$ from $V(G)$ to a set of colors such that $\varphi(u)\ne\varphi(v)$ whenever $u\sim v$. A coloring of $G$ using at most $p$ colors is called a {\em $p$-coloring} of $G$. The {\em chromatic number} $\chi(G)$ is the minimum number of colors needed to color $G$. A $\chi(G)$-coloring of $G$ is called an {\em optimal coloring} of $G$. For $X\subseteq V(G)$, we write $\omega(X)=\omega(G[X])$ and $\chi(X)=\chi(G[X])$.

A class $\mathcal G$ of graphs is {\em hereditary} if every induced subgraph of a graph in $\mathcal G$ also belongs to $\mathcal G$. A graph $G$ is {\em perfect} if $\chi(H)=\omega(H)$ for every induced subgraph $H$ of $G$. Gy\'arf\'as~\cite{Gy} introduced $\chi$-boundedness as a generalization of perfectness. A hereditary class $\mathcal G$ is {\em $\chi$-bounded} if there is a function $f$ such that $\chi(G)\le f(\omega(G))$ for every $G\in\mathcal G$. Such a function $f$ is called a {\em binding function} for $\mathcal G$. We refer the reader to the surveys of Schiermeyer and Randerath~\cite{SR19} and Scott and Seymour~\cite{SS20} for results and problems on $\chi$-boundedness.

For odd $k\ge5$, an induced $C_k$ is an {\em odd hole} and an induced $\overline{C_k}$ is an {\em odd antihole}. The following theorem is the famous Strong Perfect Graph Theorem, which implies that  every $P_4$-free graph is perfect.

\begin{theorem}\cite{CRST}\label{thm:spgt}
A graph is perfect if and only if it contains neither an odd hole nor an odd antihole.
\end{theorem}

For a $\chi$-bounded class $\mathcal G$, it is natural to ask whether $\chi(G)=\omega(G)$ for every $G\in\mathcal G$ with sufficiently large clique number. Equivalently, does there exist a constant $c$ such that $\chi(G)\le\max\{c,\omega(G)\}$ for every $G\in\mathcal G$? Ju and Huang called such a class {\em near-optimally colorable} and proposed the following problem.

\begin{problem}\label{prob:JH}\cite{JH24}
Let $F$ be a forest containing a stable set of size 3, and let $t\ge4$ be an integer. Is the class of $(F,K_t-e)$-free graphs near-optimally colorable?
\end{problem}

Ju and Huang obtained the following partial answer to Problem~\ref{prob:JH}.

\begin{theorem}\cite[Theorem~3]{JH25}\label{thm:ju}
Let $F$ be a graph and let $t\ge4$ be an integer. If $F$ contains an induced $K_{1,3}$, then the class of $(F,K_t-e)$-free graphs is not near-optimally colorable. If $F$ is an induced subgraph of $P_2\cup P_3$, then this class is near-optimally colorable.
\end{theorem}

\enlargethispage*{\baselineskip}
Since every forest that is not linear contains an induced $K_{1,3}$, it follows from Theorem~\ref{thm:ju} that it remains to consider linear forests in Problem~\ref{prob:JH}. Zhao and Zhuang~\cite{ZZ} recently proved that the class of $(P_1\cup P_5,K_t-e)$-free graphs is near-optimally colorable for every $t\ge4$. In this paper, we consider $P_2\cup P_4$, obtained from $P_2\cup P_3$ by extending the longer path by one edge.

The case $t=4$ is known. Let $G$ be a $(P_2\cup P_4,\text{diamond})$-free graph. Chen and Zhang~\cite{CZ} proved that $\chi(G)\le4$ if $\omega(G)=2$ and that $\chi(G)\le2\omega(G)-1$ if $\omega(G)\ge5$. Angeliya, Karthick and Huang~\cite{AKH} proved that $\chi(G)\le\max\{6,\omega(G)\}$ if $\omega(G)\ge3$ and that $\chi(G)=4$ if $\omega(G)=4$. Wang~\cite{W} proved that $\chi(G)=5$ if $\omega(G)=5$. Thus $\chi(G)\le2\omega(G)$, and $\chi(G)=\omega(G)$ whenever $\omega(G)\ge4$.

For $t\ge5$, we have $K_t-e=K_{t-4}+(K_4-e)$. Since $P_2\cup P_4$ is a linear forest, it follows from a result of Lan {\em et al.}~\cite{LLWZ} that the class of $(P_2\cup P_4,K_t-e)$-free graphs also has a linear binding function for each fixed $t\ge5$. To answer Problem~\ref{prob:JH} for $P_2\cup P_4$, it remains to show that $\omega(G)$ colors suffice when $\omega(G)$ is sufficiently large. We first consider the case $t=5$.

\begin{theorem}\label{thm:five}
Let $G$ be a $(P_2\cup P_4,K_5-e)$-free graph. Then $\chi(G)\le\max\{17,\omega(G)\}$. If $\omega(G)\ge10$, then $\chi(G)=\omega(G)$.
\end{theorem}

The following theorem answers Problem~\ref{prob:JH} in the affirmative for $F=P_2\cup P_4$ and every $t\ge4$.

\begin{theorem}\label{thm:main}
Let $t\ge4$ be an integer and let $G$ be a $(P_2\cup P_4,K_t-e)$-free graph. Then
$\chi(G)\le\max\left\{\binom{2t-3}{3},\omega(G)\right\}$. If $\omega(G)\ge\max\{4t-10,(t-2)^2\}$, then $\chi(G)=\omega(G)$.
\end{theorem}

For each integer $t\ge4$, let $b(t)$ be the smallest positive integer $k$ such that $\chi(G)=\omega(G)$ for every $(P_2\cup P_4,K_t-e)$-free graph $G$ with $\omega(G)\ge k$. Together with Theorem~\ref{thm:main}, the following result shows that $b(t)$ is of order $t^2$.

\begin{theorem}\label{thm:lower}
For every integer $t\ge5$, there is a $(P_2\cup P_4,K_t-e)$-free graph $G$ with
$\chi(G)=\omega(G)+1=\left\lfloor\frac{(t-1)^2}{4}\right\rfloor$.
\end{theorem}

Ju and Huang~\cite{JH24} also studied the coloring problem for near-optimally colorable classes of graphs. We obtain the following result, where $t$ need not be fixed.

\begin{theorem}\label{thm:algorithm}
Let $t\ge4$ be an integer and let $G$ be a $(P_2\cup P_4,K_t-e)$-free graph on $n$ vertices. In $O(n^3)$ time, we can determine whether $\omega(G)\ge\max\{4t-10,(t-2)^2\}$ and, if so, find a maximum clique and an optimal coloring of $G$.
\end{theorem}

In Section~\ref{sec:extension}, we study when a coloring of a maximum clique can be extended to the whole graph without using additional colors. We prove Theorem~\ref{thm:five} in Section~\ref{sec:five} and Theorems~\ref{thm:main} and~\ref{thm:lower} in Section~\ref{sec:general}. Finally, we prove Theorem~\ref{thm:algorithm} in Section~\ref{sec:algorithm}.

\section{Extending a coloring of a maximum clique}\label{sec:extension}

In this section, we show that if $Q$ is a sufficiently large maximum clique of a $(P_2\cup P_4,K_t-e)$-free graph $G$, then every $|Q|$-coloring of $G[Q]$ extends to a $|Q|$-coloring of $G$.

Let $H$ be an induced subgraph of $G$. A coloring of $G$ {\em extends} a coloring of $H$ if the two colorings agree on $V(H)$. For a coloring $\varphi$ of $H$ and $X\subseteq V(H)$, let $\varphi(X)$ be the set of colors used on $X$.

For each vertex $x$ of $G$, let $L(x)$ be a finite list of colors available at $x$. A coloring of $G$ is an {\em $L$-coloring} if each vertex $x$ receives a color in $L(x)$.

We will use the following theorem of Seinsche.

\begin{theorem}\cite{S}\label{thm:seinsche}
If $H$ is a $P_4$-free graph with at least 2 vertices, then either $H$ or $\overline H$ is disconnected.
\end{theorem}

\begin{observation}\label{obs:clique}
Let $K$ be a clique of a $(K_t-e)$-free graph $G$, where $t\ge4$, and let $x\in V(G)\setminus K$. Then either $x$ is complete to $K$ or $|N_K(x)|\le t-3$. In particular, if $K$ is a maximum clique, then $|N_K(x)|\le t-3$.
\end{observation}

\pf Suppose that $x$ has a nonneighbor $y$ in $K$. If $|N_K(x)|\ge t-2$, then $x,y$ together with any $t-2$ vertices of $N_K(x)$ induce a $K_t-e$, a contradiction. If $K$ is a maximum clique, then $x$ cannot be complete to $K$.
\qed

\begin{lemma}\label{lem:path}
Let $Q$ be a maximum clique of a $(P_2\cup P_4,K_t-e)$-free graph $G$, where $t\ge4$. If $G-Q$ contains an induced $P_4$, let $P$ be such a path. Then
\begin{equation}\label{eq:cover}
	|Q|-1\le\left|\bigcup_{x\in V(P)}N_Q(x)\right|\le 4(t-3).
\end{equation}
Consequently, $G-Q$ is $P_4$-free if $|Q|\ge4t-10$. The bound $4t-10$ is best possible.
\end{lemma}

\pf At most one vertex of $Q$ is anticomplete to $V(P)$, since two such vertices together with $V(P)$ would induce a $P_2\cup P_4$. This proves the first inequality in~\eqref{eq:cover}. By Observation~\ref{obs:clique}, each vertex of $P$ has at most $t-3$ neighbors in $Q$. Hence $|Q|-1\le4(t-3)$, and so $|Q|\le4t-11$.

To see that the bound is best possible, let $Q$ be a clique of size $4t-11$, and let $Q_1,\ldots,Q_4$ be pairwise disjoint subsets of $Q$, each of size $t-3$. Add a path $P=x_1x_2x_3x_4$ and let $N_Q(x_i)=Q_i$ for $1\le i\le 4$. Let $G$ be the resulting graph. Since $G-Q$ is a $P_4$, it suffices to show that $Q$ is a maximum clique of $G$ and that $G$ is $(P_2\cup P_4,K_t-e)$-free.

Since $Q_1,\ldots,Q_4$ are pairwise disjoint, each clique of $G$ meeting $V(P)$ has size at most $t-2$. Thus $Q$ is a maximum clique in $G$ and every clique of size $t-1$ lies in $Q$. Since each vertex of a $K_t-e$ belongs to a clique of size $t-1$, we have that $G$ is $(K_t-e)$-free.

Suppose that $G$ contains an induced $P_2\cup P_4$, say $H$. Let $P'$ be the induced $P_4$ in $H$ and let $\{u,v\}=V(H)\setminus V(P')$. Since exactly one vertex of $Q$ is anticomplete to $V(P)$, we have $P'\ne P$. Thus $P'$ meets $Q$ in one or two vertices. Since $Q$ is a clique and $\{u,v\}$ is anticomplete to $V(P')$, we have $\{u,v\}\subseteq V(P)\setminus V(P')$. As $|V(P)\setminus V(P')|\le2$, we have $V(P)\setminus V(P')=\{u,v\}$. Thus $uv$ is a component of $P$, a contradiction. Hence $G$ is $(P_2\cup P_4)$-free. \qed

\medskip

We next consider $L$-colorings of $P_4$-free graphs.

\begin{lemma}\label{lem:colors}
Let $d\ge1$ and $h\ge0$ be integers, and let $H$ be a $(P_4,K_{h+3}-e)$-free graph with $\omega(H)=r$. Let $C$ be a finite set of colors. Suppose that $L(x)\subseteq C$ and $|L(x)|\ge |C|-d$ for each $x\in V(H)$. Then $H$ admits an $L$-coloring in each of the following cases.
\begin{enumerate}
\renewcommand{\theenumi}{\roman{enumi}}
\renewcommand{\labelenumi}{\textup{(\theenumi)}}
\item\label{colors:i}$|C|\ge r+d(h+1)$.
\item\label{colors:ii}$H$ is connected, has no universal vertex and $|C|\ge(d+1)(h+1)$.
\end{enumerate}
\end{lemma}

\pf We proceed by induction on $|V(H)|$. The assertions are clear if $|V(H)|\le1$. Suppose that \partref{colors:i} holds for all graphs with fewer vertices than $H$ and for all nonnegative integers $h$. Note that, for each $C'\subseteq C$ and each $x\in V(H)$, we have $|L(x)\cap C'|=|C'|-|C'\setminus L(x)|\ge |C'|-d.$

Suppose first that $r\le h+1$. In both \partref{colors:i} and \partref{colors:ii}, we have $|C|\ge r(d+1)$. Since $H$ is $P_4$-free, it is perfect. Let $V_1,\ldots,V_r$ be a partition of $V(H)$ into $r$ stable sets. Choose $r$ pairwise disjoint subsets $C_1,\ldots,C_r$ of $C$, each of size $d+1$. For $1\le i\le r$ and each $x\in V_i$, we have $|L(x)\cap C_i|\ge1$. Thus we can color each vertex $x\in V_i$ with a color in $L(x)\cap C_i$. This proves both assertions when $r\le h+1$.

We may therefore assume that $r\ge h+2$ and first prove \partref{colors:ii}. Since $H$ is connected and $P_4$-free, $\overline H$ is disconnected by Theorem~\ref{thm:seinsche}. Let $A$ be the vertex set of a component of $\overline H$ and let $B=V(H)\setminus A$. Since $H$ has no universal vertex, every component of $\overline H$ has at least 2 vertices. Thus neither $A$ nor $B$ is a clique in $H$. Let $a=\omega(H[A])$ and $b=\omega(H[B])$. Since $A$ is complete to $B$ in $H$, we have $a+b=r$.

If $b\ge h+1$, then two nonadjacent vertices of $A$ together with a clique of size $h+1$ in $B$ induce a $K_{h+3}-e$, a contradiction. Thus $b\le h$. Similarly, $a\le h$. Moreover, $H[A]$ is $(K_{h-b+3}-e)$-free as an induced $K_{h-b+3}-e$ in $H[A]$ together with a maximum clique of $H[B]$ would induce a $K_{h+3}-e$. Similarly, $H[B]$ is $(K_{h-a+3}-e)$-free.

Since $a+b=r\ge h+2$ and $d\ge1$, we have that $a+d(h-b+1)+b+d(h-a+1)=r+d(2h+2-r)=(d+1)(h+1)-(d-1)(r-h-1)\le(d+1)(h+1)\le |C|$. Thus we can choose two disjoint subsets $C_A$ and $C_B$ of $C$ such that $|C_A|=a+d(h-b+1)$ and $|C_B|=b+d(h-a+1).$

For each $x\in A$, we have $|L(x)\cap C_A|\ge |C_A|-d$. By the induction hypothesis in \partref{colors:i} applied to $H[A]$ with $h-b$ in place of $h$, we can color each vertex $x\in A$ with a color in $L(x)\cap C_A$. Similarly, we can color each vertex $x\in B$ with a color in $L(x)\cap C_B$. Since $C_A\cap C_B=\emptyset$, we obtain an $L$-coloring of $H$. This proves \partref{colors:ii}.

We now prove \partref{colors:i}. Suppose that $|C|\ge r+d(h+1)$. If $H$ is disconnected, then each component of $H$ admits an $L$-coloring by the induction hypothesis in \partref{colors:i}. Thus we may assume that $H$ is connected. If $H$ has no universal vertex, then the assertion follows from \partref{colors:ii}  as
$|C|\ge r+d(h+1)>(d+1)(h+1).$

Suppose that $H$ has a universal vertex $v$. If $H$ is complete, then we can color its vertices one by one, since $|L(x)|\ge |C|-d\ge r$ for each $x\in V(H)$. Thus we may assume that $H$ is not complete. Two nonadjacent vertices of $H$ together with $v$ induce a $K_3-e$, and hence $h\ge1$. Moreover, $H-v$ is $(K_{h+2}-e)$-free, since an induced $K_{h+2}-e$ in $H-v$ together with $v$ would induce a $K_{h+3}-e$.

Choose $\alpha\in L(v)$ and color $v$ with $\alpha$. Let $C'=C\setminus\{\alpha\}$. Since $\omega(H-v)=r-1$ and
$|C'|=|C|-1\ge(r-1)+d(h+1)\ge(r-1)+dh$, by the induction hypothesis in \partref{colors:i} applied to $H-v$ with $h-1$ in place of $h$, we can color each vertex $x\in V(H-v)$ with a color in $L(x)\cap C'$. This completes the proof of \partref{colors:i}.
\qed

\medskip

We now apply Lemma~\ref{lem:colors} to extend a coloring of a maximum clique.\par\nobreak
\begin{lemma}\label{lem:extend}
Let $Q$ be a maximum clique of a $(K_t-e)$-free graph $G$, where $t\ge4$. Let $X$ be a subset of $V(G)\setminus Q$ such that $G[X]$ is $P_4$-free. If $p\ge\max\{\omega(G),(t-2)^2\}$, then every $p$-coloring of $G[Q]$ extends to a $p$-coloring of $G[Q\cup X]$.
\end{lemma}

\pf Let $d=t-3$. We prove a slightly stronger assertion in which some vertices of $X$ may already be colored. Let $U$ and $Y$ be two disjoint subsets of $X$ such that $U$ is a clique of size at most $d+1$ and is complete to $Y$. Then every $p$-coloring of $G[Q\cup U]$ extends to a $p$-coloring of $G[Q\cup U\cup Y]$. The lemma follows by taking $U=\emptyset$ and $Y=X$.

We proceed by induction on $|Y|$. The assertion is clear if $Y=\emptyset$. Suppose that it holds for all such pairs $U',Y'$ with $|Y'|<|Y|$. We use the same set $\{1,\ldots,p\}$ of colors throughout the proof. Let $\varphi$ be a $p$-coloring of $G[Q\cup U]$. If $G[Y]$ is disconnected, then for each component $D$ of $G[Y]$, we can extend $\varphi$ to a $p$-coloring of $G[Q\cup U\cup V(D)]$ by the induction hypothesis and therefore extend $\varphi$ to $G[Q\cup U\cup Y]$. So we may assume that $G[Y]$ is connected.

Let $s=|U|$ and let $C=\{1,\ldots,p\}\setminus\varphi(U)$. Since $U$ is a clique, $|C|=p-s$. For each $x\in Y$, let $L(x)=C\setminus\varphi(N_Q(x))$. Since $U$ is complete to $Y$, $L(x)$ is precisely the set of colors available at $x$. Thus it suffices to find an $L$-coloring of $G[Y]$. By Observation~\ref{obs:clique}, $|N_Q(x)|\le d$ for each $x\in Y$. Since $p\ge(d+1)^2$ and $s\le d+1$, we have
\begin{equation}\label{eq:list}
|L(x)|\ge |C|-d=p-s-d\ge(d+1)^2-(d+1)-d=d^2.
\end{equation}

Suppose first that $s\le d$. If $G[Y]$ has a universal vertex $v$, then by~\eqref{eq:list} we can color $v$ with a color in $L(v)$. Let $U'=U\cup\{v\}$ and $Y'=Y\setminus\{v\}$. Then $U'$ is a clique of size at most $d+1$ and is complete to $Y'$. Since $|Y'|<|Y|$, by the induction hypothesis we can extend this coloring of $G[Q\cup U']$ to a $p$-coloring of $G[Q\cup U\cup Y]$.

Suppose next that $G[Y]$ has no universal vertex. Let $h=d-s$. Then $h\ge0$ and $h+3=t-s$. Thus $G[Y]$ is $(K_{h+3}-e)$-free, since an induced $K_{h+3}-e$ in $G[Y]$ together with $U$ would induce a $K_t-e$. Moreover, $|C|=p-s\ge(d+1)^2-s=(d+1)(h+1)+ds\ge(d+1)(h+1)$. Since $G[Y]$ is connected and $P_4$-free, it follows from~\eqref{eq:list} and Lemma~\hyperref[colors:ii]{\ref*{lem:colors}\textup{(\ref*{colors:ii})}} that $G[Y]$ admits an $L$-coloring. This proves the assertion when $s\le d$.

It remains to consider the case $s=d+1$. In this case, $Y$ is a clique, since two nonadjacent vertices of $Y$ together with $U$ would induce a $K_t-e$. Let $Q'=\{v\in Q\mid\varphi(v)\in C\}$ and let $H=G[Q'\cup Y]$. Since no color in $C$ is used on $U\cup(Q\setminus Q')$, it suffices to color $H$ with colors in $C$ so that the coloring agrees with $\varphi$ on $Q'$.

An odd hole in $H$ would contain at least 3 vertices of $Q'$ or at least 3 vertices of $Y$, which is impossible since both $Q'$ and $Y$ are cliques. Moreover, every cycle in $\overline H$ alternates between $Q'$ and $Y$, and hence $H$ has no odd antihole. By Theorem~\ref{thm:spgt}, $H$ is perfect.

We next show that $\omega(H)\le |C|$. Suppose to the contrary that $H$ contains a clique $K$ of size $p-s+1$. Since $|Q'|\le |C|=p-s$, we have $K\cap Y\ne\emptyset$. Each vertex of $K\cap Y$ has at most $d$ neighbors in $Q$. Thus $|K\cap Q'|\le d$, and hence $|K\cap Y|\ge p-s+1-d\ge d^2+1\ge d+1$ by~\eqref{eq:list}. Since $U$ is complete to $Y$, each vertex of $U$ has at least $d+1$ neighbors in $K$. By Observation~\ref{obs:clique}, $U$ is complete to $K$. Thus $U\cup K$ is a clique of size $p+1$, contrary to $p\ge\omega(G)$.

Since $H$ is perfect, we have $\chi(H)=\omega(H)\le |C|$. Let $\psi$ be a coloring of $H$ with colors in $C$. Since $Q'$ is a clique, we may permute the colors in $C$ so that $\psi(v)=\varphi(v)$ for each $v\in Q'$. Thus $\psi(x)\in L(x)$ for each $x\in Y$. This completes the proof.
\qed

\medskip

\begin{corollary}\label{cor:large}
Let $Q$ be a maximum clique of a $(P_2\cup P_4,K_t-e)$-free graph $G$, where $t\ge4$. If $|Q|\ge\max\{4t-10,(t-2)^2\}$, then every $|Q|$-coloring of $G[Q]$ extends to a $|Q|$-coloring of $G$.
\end{corollary}
\pf By Lemma~\ref{lem:path}, $G-Q$ is $P_4$-free as $|Q|\ge4t-10$. Since $|Q|=\omega(G)\ge(t-2)^2$, the assertion follows from Lemma~\ref{lem:extend} with $X=V(G)\setminus Q$ and $p=|Q|$.
\qed

\section{Proof of Theorem~\ref{thm:five}}\label{sec:five}

In this section, we prove Theorem~\ref{thm:five}. We will use the following result of Bharathi and Choudum.

\begin{lemma}\cite{BC}\label{lem:cubic}
Every $(P_2\cup P_4)$-free graph $G$ satisfies $\chi(G)\le\binom{\omega(G)+2}{3}$.
\end{lemma}

\medskip

\noindent{\bf\em Proof of Theorem~\ref{thm:five}.}
Let $G$ be a $(P_2\cup P_4,K_5-e)$-free graph. Let $Q$ be a maximum clique of $G$ and let $q=|Q|$. If $q\ge10$, then $\chi(G)=q$ by Corollary~\ref{cor:large}. If $q\le3$, then $\chi(G)\le 10$ by Lemma~\ref{lem:cubic}. Thus we may assume that $4\le q\le9$. It suffices to prove that $\chi(G)\le17$.

Let $X=V(G)\setminus Q$. By Observation~\ref{obs:clique}, $|N_Q(x)|\le2$ for each $x\in X$. If $Z\subseteq X$ is anticomplete to two vertices of $Q$, then $G[Z]$ is $P_4$-free, since an induced $P_4$ in $G[Z]$ together with these two vertices would induce a $P_2\cup P_4$. Thus $G[Z]$ is perfect.

Let $S$ be a subset of $Q$ of size 2. Let $X_0=\{x\in X\mid N_S(x)=\emptyset\}$ and let $W=X\setminus X_0$. Since $X_0$ is anticomplete to $S$, $G[X_0]$ is $P_4$-free. By Lemma~\ref{lem:extend} with $p=9$, we can color $Q\cup X_0$ with at most 9 colors.

We next show that
\begin{equation}\label{eq:omegaW}
\omega(W)\le\max\{4,q-1\}.
\end{equation}
Let $K$ be a clique of size at least 5 in $G[W]$. Since each vertex of $K$ has a neighbor in $S$ and $|S|=2$, some vertex $a\in S$ has at least 3 neighbors in $K$. By Observation~\ref{obs:clique}, $a$ is complete to $K$. Thus $K\cup\{a\}$ is a clique, and hence $|K|\le q-1$. This proves~\eqref{eq:omegaW}.

If $G[W]$ is $P_4$-free, then it is perfect. By~\eqref{eq:omegaW}, we have $\chi(W)=\omega(W)\le8$, and hence $\chi(G)\le9+8=17$. Thus we may assume that $G[W]$ contains an induced $P_4$, say $P$. Since each vertex of $P$ has a neighbor in $S$, it has at most one neighbor in $Q\setminus S$. By~\eqref{eq:cover}, we have that
\begin{equation}\label{eq:path-bound}
q-1\le\left|\bigcup_{x\in V(P)}N_Q(x)\right|\le |S|+4=6.
\end{equation}
Thus $4\le q\le7$.

We now partition $W$ in the same way as we partitioned $X$. For any subset $T$ of $Q\setminus S$ of size 2, let $R=Q\setminus(S\cup T)$. Let $X_1=\{x\in W\mid N_T(x)=\emptyset\}$ and let $X_2=W\setminus X_1$. Since $X_1$ is anticomplete to $T$, $G[X_1]$ is $P_4$-free and hence perfect. Each vertex of $X_2$ has a neighbor in $S$ and a neighbor in $T$. Since it has at most 2 neighbors in $Q$, it has exactly one neighbor in each of $S$ and $T$ and no neighbor in $R$.

Since $X_0$ is anticomplete to $S$ and $G[X_0]$ is perfect, we have $\chi(X_0\cup S)=\max\{\omega(X_0),2\}\le q$. Similarly, $\chi(X_1\cup T)=\max\{\omega(X_1),2\}\le\max\{4,q-1\}$ by~\eqref{eq:omegaW}. Using pairwise disjoint sets of colors for $X_0\cup S$, $X_1\cup T$ and $X_2\cup R$, we have
\begin{equation}\label{eq:split}
\begin{aligned}
\chi(G)&\le\chi(X_0\cup S)+\chi(X_1\cup T)+\chi(X_2\cup R)\\
       &\le q+\max\{4,q-1\}+\max\{q-4,\chi(X_2)\}.
\end{aligned}
\end{equation}

\medskip

{\bf Case 1} $q\in\{6,7\}$.\par\nobreak\medskip\nobreak
Since $|R|=q-4\ge2$ and $X_2$ is anticomplete to $R$, $G[X_2]$ is $P_4$-free and hence perfect. By~\eqref{eq:split}, it suffices to choose $T$ so that $\omega(X_2)\le4$.

Suppose that $K$ is a clique of size 5 in $G[X_2]$. As in the proof of~\eqref{eq:omegaW}, some vertex $a\in S$ is complete to $K$. Since each vertex of $K$ also has a neighbor in $T$, the same argument shows that some vertex $b\in T$ is complete to $K$. Thus $K\cup\{a,b\}$ is a clique of size 7. Consequently, if $q=6$, then $\omega(X_2)\le4$ for any choice of $T$, and hence $\chi(G)\le6+5+4=15$.

We may therefore assume that $q=7$. Then equality holds throughout~\eqref{eq:path-bound}. Thus both vertices of $S$ and exactly 4 vertices of $Q\setminus S$ have a neighbor in $V(P)$. Since each vertex of $P$ has at most one neighbor in $Q\setminus S$, each has exactly one such neighbor and these 4 neighbors are distinct. It follows that each vertex of $P$ has exactly one neighbor in $S$. Since $P$ is connected, there exist two adjacent vertices $x,y$ of $P$ whose neighbors in $S$ are distinct.

Let $c$ and $d$ be the neighbors of $x$ and $y$ in $Q\setminus S$, respectively. Let $z$ be the unique vertex of $Q$ anticomplete to $V(P)$. Choose $T=Q\setminus(S\cup\{c,d,z\})$. Then $|T|=2$, $R=\{c,d,z\}$ and $x,y\in X_1$. Notice that $zcxy$ is an induced $P_4$, since $z$ is anticomplete to $\{x,y\}$ and $c\not\sim y$.

We claim that $\omega(X_2)\le4$ for this choice of $T$. Suppose to the contrary that $G[X_2]$ contains a clique $K$ of size 5. As shown above, there exist $a\in S$ and $b\in T$ such that $K'=K\cup\{a,b\}$ is a clique of size 7. Since $K'$ is a maximum clique of $G$ and $x,y\notin K'$, we have $|N_{K'}(x)|\le2$ and $|N_{K'}(y)|\le2$ by Observation~\ref{obs:clique}. Since $a$ is adjacent to exactly one of $x$ and $y$, we have
\[
|N_K(x)\cup N_K(y)|\le |N_{K'}(x)|+|N_{K'}(y)|-1\le3.
\]
Since $|K|=5$, we can choose two distinct vertices $u,v\in K$ anticomplete to $\{x,y\}$. Moreover, $K$ is anticomplete to $\{c,z\}$ since $c,z\in R$. Now $\{u,v,z,c,x,y\}$ induces a $P_2\cup P_4$, a contradiction. Thus $\chi(X_2)=\omega(X_2)\le4$, and hence $\chi(G)\le7+6+4=17$ by~\eqref{eq:split}.

\medskip

{\bf Case 2} $q\in\{4,5\}$.\par\nobreak\medskip\nobreak
By~\eqref{eq:split}, it suffices to prove that $\chi(X_2)\le8$. Since $|R|\le1$, we will partition $X_2$ into sets each of which is anticomplete to at least 2 vertices of $Q$.

Suppose first that $q=5$. Let $S=\{a,b\}$ and let $R=\{z\}$. Since each vertex of $X_2$ has exactly one neighbor in $S$, the sets $N_{X_2}(a)$ and $N_{X_2}(b)$ form a partition of $X_2$. Notice that $N_{X_2}(a)$ is anticomplete to $\{b,z\}$ and $N_{X_2}(b)$ is anticomplete to $\{a,z\}$. Thus the graphs induced by these two sets are $P_4$-free and hence perfect. By~\eqref{eq:omegaW}, $\omega(W)\le4$, so each of the two sets can be colored with at most 4 colors. Thus $\chi(X_2)\le8$.

Suppose next that $q=4$. For each $a\in S$ and $b\in T$, let $Y_{ab}=\{x\in X_2\mid N_Q(x)=\{a,b\}\}$. Since $Y_{ab}$ is anticomplete to the two vertices of $Q\setminus\{a,b\}$, $G[Y_{ab}]$ is $P_4$-free and hence perfect. Since $\{a,b\}$ is complete to $Y_{ab}$, we have $\chi(Y_{ab})=\omega(Y_{ab})\le q-2=2$. As the 4 sets $Y_{ab}$ cover $X_2$, we have $\chi(X_2)\le4\cdot2=8$.

In both cases, $\chi(G)\le q+4+8\le17$ by~\eqref{eq:split}. This completes the proof of Theorem~\ref{thm:five}.
\qed

\section{Proofs of Theorems~\ref{thm:main} and~\ref{thm:lower}}\label{sec:general}

In this section, we prove Theorems~\ref{thm:main} and~\ref{thm:lower}. We first recall the following result of Prashant, Francis and Francis Raj on $(P_2\cup P_3,K_t-e)$-free graphs.

\begin{theorem}\cite[Theorem~4.1]{PFR}\label{thm:pfr}
Let $t\ge4$ and let $G$ be a $(P_2\cup P_3,K_t-e)$-free graph. If $\omega(G)\ge3t-7$, then $G$ is perfect.
\end{theorem}

\medskip

\noindent{\bf\em Proof of Theorem~\ref{thm:main}.}
Let $G$ be a $(P_2\cup P_4,K_t-e)$-free graph, where $t\ge4$. Let $Q$ be a maximum clique of $G$ and let $q=|Q|$. If $q\ge\max\{4t-10,(t-2)^2\}$, then $\chi(G)=q$ by Corollary~\ref{cor:large}. For $q<\max\{4t-10,(t-2)^2\}$, it suffices to prove that $\chi(G)\le\binom{2t-3}{3}$.

Let $n=t-2$. If $q\le2n-1$, then by Lemma~\ref{lem:cubic}, we have that
$\chi(G)\le\binom{q+2}{3}\le\binom{2n+1}{3}=\binom{2t-3}{3}.$ Thus we may assume that $2n\le q<\max\{4n-2,n^2\}$.

Since $q\ge2n$, we can partition $Q$ into $n$ sets $Q_1,\ldots,Q_n$, each of size at least 2. By Observation~\ref{obs:clique}, each vertex $x\in V(G)\setminus Q$ has at most $t-3=n-1$ neighbors in $Q$. Thus $x$ is anticomplete to at least one of $Q_1,\ldots,Q_n$. For each such $x$, choose one index $i$ for which $x$ is anticomplete to $Q_i$. For $1\le i\le n$, let $X_i$ be the set of vertices for which $i$ was chosen. Then $X_1,\ldots,X_n$ are pairwise disjoint and their union is $V(G)\setminus Q$.

For $1\le i\le n$, $X_i$ is anticomplete to $Q_i$. If $G[X_i]$ contains an induced $P_4$, then this $P_4$ together with two vertices of $Q_i$ induces a $P_2\cup P_4$, a contradiction. Thus $G[X_i]$ is $P_4$-free and hence perfect. It follows that $\chi(Q_i\cup X_i)=\max\{|Q_i|,\omega(X_i)\}\le q$. Using pairwise disjoint sets of colors for $Q_1\cup X_1,\ldots,Q_n\cup X_n$, we have $\chi(G)\le nq$.

Since $4n-2\le n^2+2$, we have $q\le n^2+1$. It follows that
$\chi(G)\le nq\le n(n^2+1)\le\frac{n(4n^2-1)}{3}=\binom{2t-3}{3},$ where the last inequality follows from $n\ge2$. This proves Theorem~\ref{thm:main}.
\qed

\medskip

For $(P_2\cup P_3,K_t-e)$-free graphs, the condition $\omega(G)\ge3t-7$ in Theorem~\ref{thm:pfr} ensures that $G$ is perfect. We next show that when $P_2\cup P_3$ is replaced by $P_2\cup P_4$, even the equality $\chi(G)=\omega(G)$ cannot be guaranteed by a condition of the form $\omega(G)\ge at+b$, where $a$ and $b$ are constants.

\medskip

\noindent{\bf\em Proof of Theorem~\ref{thm:lower}.}
Let $t\ge5$ and let $k=\lfloor\frac{t-1}{2}\rfloor$, $s=\lceil\frac{t-1}{2}\rceil-1$ and $q=k(s+1)-1$. Then $k\ge2$, $s\ge1$, $k+s=t-2$ and $q+1=\lfloor\frac{(t-1)^2}{4}\rfloor$. We will construct a $(P_2\cup P_4,K_t-e)$-free graph $G$ with $\omega(G)=q$ and $\chi(G)=q+1$.

Let $Q$ be a clique of size $q$. For $1\le i\le k$, add a stable set $A_i$ consisting of one vertex $x_{i,S}$ for each subset $S$ of $Q$ of size $s$. Join each $x_{i,S}$ to precisely the vertices of $S$ in $Q$, and make $A_i$ complete to $A_j$ for $1\le i<j\le k$. Let $G$ be the resulting graph and let $A=\bigcup_{i=1}^k A_i$. Then $G[A]$ is a complete $k$-partite graph with parts $A_1,\ldots,A_k$.

\begin{figure}[htbp]
\centering
\includegraphics[width=5.65cm]{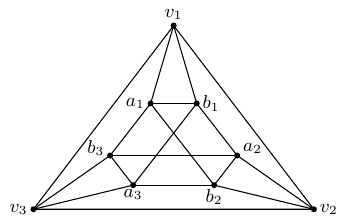}
\caption{The graph for $t=5$ with $A_1=\{a_1,a_2,a_3\}$ and $A_2=\{b_1,b_2,b_3\}$.}\label{fig:example}
\end{figure}

Figure~\ref{fig:example} illustrates the construction for $t=5$. In this case, $k=2$, $s=1$ and $q=3$. In the figure, $Q=\{v_1,v_2,v_3\}$, $a_i=x_{1,\{v_i\}}$ and $b_i=x_{2,\{v_i\}}$ for $1\le i\le3$.

Let $K$ be a clique of $G$ meeting $A$, say $x_{i,S}\in K$. Since $K\cap Q\subseteq S$ and $K$ contains at most one vertex of each $A_j$, we have $|K|\le s+k=t-2$. Since $q-(s+k)=(k-1)s-1\ge0$, $Q$ is a maximum clique of $G$. Moreover, every clique of size $t-1$ in $G$ is contained in $Q$. Since each vertex of a $K_t-e$ belongs to a clique of size $t-1$, an induced $K_t-e$ in $G$ would be contained in $Q$, a contradiction. Thus $G$ is $(K_t-e)$-free.

Suppose that $G$ contains an induced $P_2\cup P_4$, say $H$. Let $P$ be the induced $P_4$ in $H$ and let $\{u,v\}=V(H)\setminus V(P)$. Since $Q$ is a clique and $G[A]$ is complete $k$-partite, both $G[Q]$ and $G[A]$ are $P_4$-free. Thus $V(P)$ meets both $Q$ and $A$. As $\{u,v\}$ is anticomplete to $V(P)\cap Q$, we have $u,v\in A$. Choose $i$ such that $V(P)\cap A_i\ne\emptyset$. Since $A\setminus A_i$ is complete to $A_i$, both $u$ and $v$ belong to $A_i$, contrary to $u\sim v$. Thus $G$ is $(P_2\cup P_4)$-free.

We next prove that $\chi(G)\ge q+1$. Suppose to the contrary that $G$ admits a $q$-coloring $\varphi$. Since $Q$ is a clique of size $q$, all $q$ colors occur on $Q$. If $|\varphi(A_i)|\le s$ for some $i$, then we can choose a subset $S$ of $Q$ of size $s$ such that $\varphi(A_i)\subseteq\varphi(S)$. Since $x_{i,S}\in A_i$, we have $\varphi(x_{i,S})\in\varphi(S)$, contrary to the fact that $x_{i,S}$ is complete to $S$. Thus $|\varphi(A_i)|\ge s+1$ for $1\le i\le k$.

Since $A_i$ is complete to $A_j$ for $i\ne j$, the sets $\varphi(A_1),\ldots,\varphi(A_k)$ are pairwise disjoint. Thus $|\varphi(A)|=\sum_{i=1}^k|\varphi(A_i)|\ge k(s+1)=q+1$, a contradiction.

Finally, choose $k$ pairwise disjoint sets of colors $C_1,\ldots,C_k$, each of size $s+1$. Color $Q$ with any $q$ distinct colors in $\bigcup_{i=1}^k C_i$. For $1\le i\le k$ and each $x_{i,S}\in A_i$, at most $s$ colors of $C_i$ occur on $S$. Thus we can color $x_{i,S}$ with a color in $C_i$ not used on $S$. Since each $A_i$ is a stable set and the sets $C_1,\ldots,C_k$ are pairwise disjoint, we obtain a $(q+1)$-coloring of $G$. Hence $\chi(G)=\omega(G)+1=q+1=\lfloor\frac{(t-1)^2}{4}\rfloor$.
\qed

\section{Proof of Theorem~\ref{thm:algorithm}}\label{sec:algorithm}

We first show how to find a maximum clique of $G$ when $\omega(G)\ge4t-10$ and then use the proofs of Lemmas~\ref{lem:colors} and~\ref{lem:extend} to extend a coloring of this clique to $G$.

\begin{lemma}\label{lem:find}
Let $t\ge4$ be an integer and let $G$ be a $(P_2\cup P_4,K_t-e)$-free graph on $n$ vertices. In $O(n^3)$ time, we can either find a maximum clique of $G$ or conclude that $\omega(G)<4t-10$.
\end{lemma}

\pf We construct a family $\mathcal Q$ of cliques of $G$. We will show that every maximum clique of $G$ belongs to $\mathcal Q$ if $\omega(G)\ge4t-10$.

Let $D$ be the set of vertices of $G$ having two nonadjacent neighbors. Let $\mathcal Q$ consist initially of the cliques $\{v\}\cup N(v)$ for $v\in V(G)\setminus D$. If $D$ is a clique, we add $D$ to $\mathcal Q$ and the construction is complete. Suppose that $D$ is not a clique. Choose two nonadjacent vertices $u,v\in D$. For each $x\in\{u,v\}$, choose two nonadjacent neighbors of $x$ and consider the two edges joining $x$ to these neighbors.

For each of the 4 edges, say $ab$, let $A=V(G)\setminus (N(a)\cup N(b))$. For each $w\in A$, let $K=\{w\}\cup N_A(w)$. If $K$ is a clique, we consider the vertices of $V(G)\setminus K$ one by one and add a vertex whenever it is complete to the current clique. We add the resulting clique to $\mathcal Q$.

Let $Q$ be a maximum clique of $G$ with $|Q|\ge4t-10$. We will show that $Q\in\mathcal Q$. If $Q\setminus D$ contains a vertex $z$, then $\{z\}\cup N(z)$ is a clique containing $Q$ and hence equals $Q$. Thus we may assume that $Q\subseteq D$. If $D$ is a clique, then $Q=D\in\mathcal Q$. Otherwise, at least one of $u$ and $v$, say $u$, does not belong to $Q$. As the two chosen neighbors of $u$ are nonadjacent, at most one of them belongs to $Q$. Thus at least one of the 4 edges, say $ab$, is in $G-Q$.

Let $A$ be the set defined above for $ab$ and let $B=A\cap Q$. Then $G[A]$ is $P_4$-free, since an induced $P_4$ in $G[A]$ together with $a,b$ would induce a $P_2\cup P_4$. Let $d=t-3$. By Observation~\ref{obs:clique}, each vertex of $G-Q$ has at most $d$ neighbors in $Q$. Thus
$|B|=|Q|-|N_Q(a)\cup N_Q(b)|\ge4t-10-2d=2d+2.$

We claim that the sets $N_B(x)$, $x\in A\setminus B$, are linearly ordered by inclusion. Otherwise, there exist $x,y\in A\setminus B$ and $b_1,b_2\in B$ such that $b_1\in N_B(x)\setminus N_B(y)$ and $b_2\in N_B(y)\setminus N_B(x)$. Since $|N_B(x)\cup N_B(y)|\le2d<|B|$, we can choose $b_3\in B$ anticomplete to $\{x,y\}$. If $x\not\sim y$, then $xb_1b_2y$ is an induced $P_4$. If $x\sim y$, then $yxb_1b_3$ is an induced $P_4$. Both cases contradict the fact that $G[A]$ is $P_4$-free.

It follows that the union of the sets $N_B(x)$, $x\in A\setminus B$, has size at most $d$. Choose $w\in B$ anticomplete to $A\setminus B$. Then $\{w\}\cup N_A(w)=B$. Since $|B|>d$, no vertex of $G-Q$ is complete to $B$, while $Q\setminus B$ is complete to $B$. Thus the clique obtained from $B$ is $Q$, and hence $Q\in\mathcal Q$.

Using the adjacency matrix of $G$, we can find $D$ and choose the 4 edges, if needed, in $O(n^3)$ time. For each edge and each $w\in A$, it takes $O(n^2)$ time to check whether $\{w\}\cup N_A(w)$ is a clique and, if so, to extend it. Thus we can find $\mathcal Q$ in $O(n^3)$ time. If $\mathcal Q$ contains a clique of size at least $4t-10$, then a largest member of $\mathcal Q$ is a maximum clique of $G$. Otherwise, $\omega(G)<4t-10$.
\qed

\medskip

We next consider the problem of coloring a clique from lists. Let $Y$ be a clique of $G$ and let $L(x)\subseteq C$ for each $x\in Y$, where $C$ is a finite set of colors. Consider the bipartite graph with parts $Y$ and $C$ in which each $x\in Y$ is adjacent precisely to the colors in $L(x)$. An $L$-coloring of $G[Y]$ corresponds to a set of $|Y|$ pairwise disjoint edges in this graph, that is, a matching saturating $Y$.

\medskip

\noindent{\bf\em Proof of Theorem~\ref{thm:algorithm}.}
By Lemma~\ref{lem:find}, we can determine in $O(n^3)$ time whether $\omega(G)\ge\max\{4t-10,(t-2)^2\}$ and, if so, find a maximum clique $Q$ of $G$. Suppose that this inequality holds. We color the vertices of $Q$ with $|Q|$ distinct colors. By Corollary~\ref{cor:large}, this coloring extends to a $|Q|$-coloring of $G$. If $Q=V(G)$, we are done. Otherwise, we show how to find such an extension in $O(n^3)$ time.

By Lemma~\ref{lem:path}, $G-Q$ is $P_4$-free. We start with $G-Q$ and apply the following procedure to each graph $H$ with at least 2 vertices. If $H$ is disconnected, we take its components. If $H$ is connected and has a universal vertex $v$, we take $H[\{v\}]$ and $H-v$. If $H$ is connected and has no universal vertex, then $\overline H$ is disconnected by Theorem~\ref{thm:seinsche}. In this case, let $A$ be the vertex set of a component of $\overline H$ and take $H[A]$ and $H-A$. In the last two cases, the vertex sets of the two graphs are complete to each other in $H$. We repeat this procedure until each graph has only one vertex.

Starting with single vertices, we can find the clique number and an optimal coloring of each graph in the decomposition. For distinct components, we take the maximum of their clique numbers and reuse the same colors. For two sets complete to each other, we add their clique numbers and use disjoint sets of colors. There are $O(n)$ graphs in the decomposition, since each graph with at least 2 vertices is split into at least 2 nonempty subgraphs. It takes $O(n^2)$ time to process each graph.

We now follow the proofs of Lemmas~\ref{lem:colors} and~\ref{lem:extend}, choosing the same universal vertices and the same components as in the decomposition. In particular, the stable sets needed in the proof of Lemma~\ref{lem:colors} are the color classes of an optimal coloring already found. Each graph in the decomposition is considered only a constant number of times. Since $|Q|\le n$, it takes $O(n^2)$ time at each step to form the lists and choose the required sets of colors. Thus the total time for these steps is $O(n^3)$.

It remains to consider the case $|U|=d+1$ in the proof of Lemma~\ref{lem:extend}, where $d=t-3$. In this case, $Y$ is a clique and $G[Y]$ admits an $L$-coloring. Thus the bipartite graph defined above has a matching saturating $Y$. Let $M$ be a matching, initially empty. If $M$ does not saturate $Y$, choose a vertex $y\in Y$ not covered by $M$. Let $M'$ be a matching saturating $Y$. In the graph with edge set $(M'\setminus M)\cup(M\setminus M')$, the component containing $y$ is a path whose edges belong alternately to $M'$ and $M$. As $M'$ saturates $Y$, the other end of this path is a color not covered by $M$.

We can find such a path without knowing $M'$. We search from $y$, using edges not in $M$ from $Y$ to $C$ and edges in $M$ from $C$ to $Y$. Each search takes $O(n^2)$ time. Replacing the edges of $M$ on this path by the other edges of the path increases the size of $M$ by 1. Thus we can color $Y$ in $O(|Y|n^2)$ time. Let $Y_1,\ldots,Y_k$ be the sets $Y$ arising in this case. Since the coloring procedure stops at each $Y_i$ and distinct branches of the recursion deal with disjoint sets of vertices, the sets $Y_1,\ldots,Y_k$ are pairwise disjoint. Thus
$\sum_{i=1}^k |Y_i|\le n-|Q|,$ and hence the total time for finding these matchings is $O(n^2\sum_{i=1}^k |Y_i|)=O(n^3)$. The resulting coloring uses $|Q|=\omega(G)$ colors and hence is optimal.
\qed

\section*{Declarations}

\noindent\textbf{Conflict of interest.} The authors declare that there is no conflict of interest.

\medskip

\noindent\textbf{Data availability.} No data was used for the research described in the article.

\medskip

\noindent\textbf{Use of generative AI.} We used ChatGPT to help us develop the algorithm and its proof in Section~\ref{sec:algorithm}, draw the figures and polish the English in the manuscript. We take full responsibility for the contents of the paper.

\end{document}